\documentclass[twoside]{article}
\usepackage{amsmath,amssymb,amsthm,latexsym,bm,indentfirst,wasysym}
\usepackage{graphicx,epsfig,amscd,mathrsfs,multirow}
\usepackage{cite}
\usepackage{caption}
\usepackage{color}
\usepackage[colorlinks,linkcolor=black,anchorcolor=black,citecolor=black]{hyperref}
\numberwithin{equation}{section}
\usepackage{titlesec}
\titleformat{\section}{\large\bfseries}{}{0pt}{}

\input xy
\xyoption{all}
\input scrload.tex

\allowdisplaybreaks[4]

\newcommand{\C}{\mathbb C}
\catcode`@=11
\long\def\@makefntext#1{\noindent #1}
\newskip\tabcentering \tabcentering=1000pt plus 1000pt minus 1000pt
\def\MCH#1#2{\setbox0=\hbox{\raise#1\hbox{#2}}\smash{\box0}}

\def\@evenfoot{}\def\@oddfoot{}

\def\@evenhead{\hbox to\textwidth{\small\rm\thepage \hfill
{\it HU Na and  HUANG Zhigang}}} 

\def\@oddhead{\hbox to \textwidth{\small{\it
Entire Solutions of a Quartic Nonlinear ODE
} \hfill\thepage}}   

\catcode`@=12

\def\bc{\begin{center}}
\def\ec{\end{center}}
\def\no{\noindent}
\def\hang{\hangindent\parindent}
\def\textindent#1{\indent\llap{\qquad #1\ \ \enspace}\ignorespaces}
\def\ref{\par\hang\textindent}

\begin{document}


\abovedisplayskip=6pt plus 1pt minus 1pt \belowdisplayskip=6pt
plus 1pt minus 1pt
\thispagestyle{empty} \vspace*{-1.0truecm} \noindent
\vskip 10mm \bc{\Large\bf Entire Solutions of a Quartic Nonlinear Differential Equation Arising from a Trigonometric Identity   
\footnotetext{\footnotesize
Supported by NNSF of China (Grant No.12571079).\\
* Corresponding author\\  
E-mail address: 19825998909@163.com (HU Na); alexehuang@sina.com (HUANG Zhigang)
} } \ec  

\vskip 5mm
\bc{\bf HU Na,\ \ \ HUANG Zhigang$^{*}$\\  
{\small\it  School of Mathematics, Suzhou University of Science and Technology,~~~~~~~~~~~~~~~~\\ Suzhou $215009$, P. R. China;

}}\ec   

\vskip 1 mm

{\narrower\noindent{\small {\small\bf Abstract}\ \ This paper is concerned with nonlinear differential equations associated with the trigonometric identity
\[
\cos 4z=\cos^4 z-6\cos^2 z\sin^2 z+\sin^4 z,
\]
specifically equations of the form
\[
\big(f(z)\big)^4+a\big(f(z)\big)^2\big(f'(z)\big)^2+\big(f'(z)\big)^4
=p_1e^{\lambda z}+p_2e^{-\lambda z},
\]
where $a,p_1,p_2,\lambda$ are nonzero constants and $9a\lambda^2+16\neq0$. Using Nevanlinna theory, we show that such an equation possesses entire solutions if and only if $(a,\lambda^2)=(6,16)$ or $(-6,-16)$, in which case the entire solutions are exactly $f(z)=c_1e^{\lambda z/4}+c_2e^{-\lambda z/4}$ with $8c_1^4=p_1$ and $8c_2^4=p_2$.

\vspace{1mm}\baselineskip 12pt

\no{\small\bf Keywords}\ \ Entire function; Nonlinear differential equations; Nevanlinna theory 

\par

\vspace{2mm}

\no{\small\bf MR(2020) Subject Classification\ 34M05; 30D35 

}}

\baselineskip 15pt

\section{1. Introduction}


Nevanlinna theory is the standard framework for studying the growth of entire and meromorphic solutions of complex differential equations. We shall use the usual notations $m(r,f)$, $N(r,f)$, $T(r,f)$ and $S(r,f)$ (see \cite{1}, \cite{2}). The standard tools in this area are Clunie's lemma for differential polynomials \cite{3} and Gundersen's estimates for logarithmic derivatives \cite{4}; in the present paper we shall mainly use \cite{4}, the growth theory of exponential polynomials \cite{5}, and Wiman--Valiron theory \cite{6}, the latter describing the local behaviour of an entire function near points of maximum modulus.

The problem of describing all entire solutions of a nonlinear differential equation, or of showing that none exist, is both intriguing and theoretically deep. Considerable progress has been made across various equation types, such as Schwarzian type, Painlev\'e type, and others. In particular, nonlinear differential equations whose right-hand side consists of a combination of two or more exponential terms have attracted considerable attention, and results on the existence and classification of entire solutions in this direction can be found in \cite{7,8,9,10,11,12,13,14,15,16} and the references therein. Among these, equations of binomial type associated with elementary trigonometric identities have been studied extensively; for instance, the triple-angle identity for sine yields the following result of Yang and Li \cite{17}.
\\[8pt]
{\bf Theorem 1.1}\cite{17}
The equation $4f^3+3f''=-\sin 3z$ has exactly the following entire solutions:
\[
f(z)=\sin z,\qquad
f(z)=\frac{\sqrt3}{2}\cos z-\frac12\sin z,\qquad
f(z)=-\frac{\sqrt3}{2}\cos z-\frac12\sin z.
\]
In 2022, Gundersen, L\"u, Ng, and Yang \cite{18} considered equations related to the trigonometric
identities $(\cos z)^2-(\sin z)^2=\cos 2z$.
\\[8pt]
{\bf Theorem 1.2}\cite{18}
The entire solutions of $f^2-(f')^2=\cos 2z$ are $f(z)=\pm\cos z$ and $f(z)=\pm i\sin z$.\\
\\[8pt]
Gao and Gao \cite{19} studied a more general equation.\\
{\bf Theorem 1.3}\cite{19}
Let $a,p_1,p_2,\lambda\in\mathbb{C}\setminus\{0\}$ satisfy $9a\lambda^2+4\ne0$. The equation
\[
f^2+a(f')^2=p_1e^{\lambda z}+p_2e^{-\lambda z}
\]
has an entire solution if and only if $a\lambda^2=-1$ or $a\lambda^2=4$. If $a\lambda^2=-1$, all its entire solutions are
\[
f(z)=\frac{p_1}{2t}e^{\lambda z}+\frac{p_2}{2t}e^{-\lambda z}+t,
\qquad t^4+p_1p_2=0.
\]
If $a\lambda^2=4$, all its entire solutions are
\[
f(z)=A e^{\frac{\lambda z}{2}}+B e^{-\frac{\lambda z}{2}},\qquad
A^{2}=\frac{p_{1}}{2},\quad B^{2}=\frac{p_{2}}{2}.
\]
\\[8pt]
The identity $\cos 3z=\cos^3z-3\sin^2z\cos z$ motivates the following results of Gao, Liu, and Gao \cite{20}.\\
{\bf Theorem 1.4}\cite{20}
All entire solutions of the differential equation
\[
\big(f(z)\big)^3-3f(z)\big(f'(z)\big)^2=\cos3z
\]
are of the form $f(z)=c_1 e^{iz}+c_2 e^{-iz}$, where the constants $c_1,c_2$ satisfy
\[
c_1^3=\frac{1}{8},\quad c_2^3=\frac{1}{8}.
\]
\\[8pt]
{\bf Theorem 1.5}\cite{20}
All entire solutions of the differential equation
\[
\big(f(z)\big)^3+3\big(f'(z)\big)^2 f''(z)=\cos3z
\]
are of the form $f(z)=c_1 e^{iz}+c_2 e^{-iz}$, where the constants $c_1,c_2$ satisfy
\[
c_1^3=\frac{1}{8},\quad c_2^3=\frac{1}{8}.
\]
\\[8pt]
Li, Wu, and Xu \cite{21} studied a generalization with two exponential terms.\\
{\bf Theorem 1.6}\cite{21}
Let $a,p_1,p_2,\lambda$ be non-zero constants satisfying $16a\lambda^4+25\neq 0$. Then the differential equation
\[
\big(f(z)\big)^3+a\big(f'(z)\big)^2 f''(z)=p_1 e^{\lambda z}+p_2 e^{-\lambda z}
\]
has entire solutions if and only if $a\lambda^4=3^5$ or $a\lambda^4=-1$. Moreover:
\begin{enumerate}
\item[(i)] If $a\lambda^4=3^5$, then
\[
f(z)=c_1 e^{\lambda z/3}+c_2 e^{-\lambda z/3},
\]
where $c_1^3=\dfrac{p_1}{4}$, $c_2^3=\dfrac{p_2}{4}$.
\item[(ii)] If $a\lambda^4=-1$, then
\[
f(z)=c_3 e^{\lambda z}+c_4 e^{-\lambda z},
\]
where $c_3^3=\dfrac{p_1^2}{4p_2}$, $c_4^3=\dfrac{p_2^2}{4p_1}$.
\end{enumerate}
\vspace{8pt}

Motivated by the above results, we study the fourth-angle identity
\[
\cos 4z=\cos^4z-6\cos^2z\sin^2z+\sin^4z,
\]
and the corresponding quartic nonlinear differential equation.\\
{\bf Theorem 1.7}
Let $a,p_1,p_2$ and $\lambda$ be non-zero constants satisfying $9a\lambda^2+16\neq 0$. Then the equation
\begin{equation}\label{1.1}
(f(z))^4 + a(f(z))^2(f'(z))^2 + (f'(z))^4 = p_1 e^{\lambda z} + p_2 e^{-\lambda z}
\end{equation}
has an entire solution if and only if
\[
(a,\lambda^2)=(6,16)\qquad\text{or}\qquad (a,\lambda^2)=(-6,-16).
\]
In either case the entire solutions of \eqref{1.1} are exactly the functions
\begin{equation}\label{1.2}
f(z)=c_1 e^{\lambda z/4}+c_2 e^{-\lambda z/4},
\qquad 8c_1^4=p_1,\quad 8c_2^4=p_2 .
\end{equation}
\vspace{8pt}

{\bf Remark 1.8}\ \ We collect four comments on Theorem~1.7.

1.  Only $\lambda^2$ occurs in the admissible sets, so both $\lambda=\pm4$ (with $a=6$) and $\lambda=\pm4i$ (with $a=-6$) are allowed. The exponent $\lambda z/4$ in \eqref{1.2} records this: $e^{\lambda z/4}=e^{z}$ for $\lambda=4$ and $e^{-z}$ for $\lambda=-4$, and $8c_1^4=p_1$ always refers to the coefficient of $e^{\lambda z/4}$. Normalizing the solution as $Ae^{z}+Be^{-z}$ instead would require interchanging the relations for $p_1$ and $p_2$ when the sign of $\lambda$ is reversed.

2.  For $a=-6$, $\lambda=4i$ and $p_1=p_2=\frac12$, equation \eqref{1.1} becomes
\[
(f)^4-6(f)^2(f')^2+(f')^4=\cos 4z,
\]
and $f(z)=\cos z$ is a solution, by the fourth-angle identity. By Theorem~1.7 all entire solutions satisfy $8c_1^4=8c_2^4=\frac12$, that is, $c_1=\frac12e^{i\alpha}$ and $c_2=\frac12e^{i\beta}$ with $\alpha,\beta\in\{0,\frac{\pi}{2},\pi,\frac{3\pi}{2}\}$; since
\[
c_1e^{iz}+c_2e^{-iz}=e^{\frac{i(\alpha+\beta)}{2}}\cos\Big(z+\frac{\alpha-\beta}{2}\Big),
\]
there are exactly $16$ solutions, among them $\pm\cos z$, $\pm i\cos z$, $\pm\sin z$ and $\pm i\sin z$. This is the natural quartic counterpart of \cite[Theorem 7]{19}, where $(\cos z)^4-(\sin z)^4=\cos 2z$ leads to eight solutions of $f^4-(f')^4=\cos2z$. For $a=6$, $\lambda=4$ and $p_1=p_2=\frac12$ one obtains instead the hyperbolic analogue
\[
(f)^4+6(f)^2(f')^2+(f')^4=\cosh 4z,
\]
since $\cosh4z=\cosh^4z+6\cosh^2z\sinh^2z+\sinh^4z$. In this case the $16$ solutions are
\[
f(z)=e^{\frac{i(\alpha+\beta)}{2}}\cosh\Big(z+\frac{i(\alpha-\beta)}{2}\Big).
\]
Thus the two admissible cases correspond to the two signs of the middle term in $u^4+au^2v^2+v^4$.

3.  In contrast with the quadratic case \cite[Theorem 8(i)]{19}, where the solutions $f=r_ie^{\lambda z}+s_ie^{-\lambda z}+t_i$ contain a constant term with $t_i^4+p_1p_2=0$, the solutions \eqref{1.2} contain no constant term; by Cases 1.1 and 1.2 of Section 3 this is not accidental, since $f=c_1e^{tz}+c_2e^{-tz}+c_0$ with $c_0\neq0$ is impossible for every admissible value of $\kappa=t^2$.

4. {\em On the hypothesis $9a\lambda^2+16\neq0$.} This restriction is used only once, in the proof that $f'''/f'$ is entire (Section 3), and since $a\lambda^2=96$ in both admissible cases it does not restrict the classification of Theorem~1.7. We do not claim it to be necessary: whether \eqref{1.1} admits entire solutions when $9a\lambda^2+16=0$ is not decided here. When $9a\lambda^2+16=0$, the relation $3af''(z_0)+2f(z_0)=0$ and the relation deduced from \eqref{3.5} at a zero $z_0$ of $f'$ are equivalent --- both reduce to $f''(z_0)=-2f(z_0)/(3a)$ --- so no contradiction arises, and this is exactly where the argument breaks down.

\baselineskip 15pt
\section{2. Preliminary lemmas}

\noindent{\bf Lemma 2.1}\cite{1}
Let $f_j(z)$ and $g_j(z)\ (1\le j\le n,\ n\ge 2)$ be entire functions, where $g_1,\dots,g_n$ are polynomials, satisfying the following conditions:
\begin{enumerate}
    \item[(i)] $\sum_{j=1}^{n} f_j(z)e^{g_j(z)} \equiv 0$;
    \item[(ii)] $\rho(f_j)<\rho\left(e^{g_h-g_k}\right)$ for $1\le j\le n$ and $1\le h<k\le n$.
\end{enumerate}
Then $f_j(z)\equiv 0\ (1\le j\le n)$.\\[8pt]
\noindent{\bf Lemma 2.2}\cite{1}
Let $f(z)$ be a meromorphic function in the complex plane. Then $f(z)$ and its derivative have the same order.
\\[8pt]
\noindent{\bf Lemma 2.3}\cite{2}
Let $P(z)$ be a non-zero polynomial of degree $n$ . Then every nontrivial solution $f$ of the equation
$$f''(z)+P(z)f(z)=0$$
satisfies
$$\rho(f)=\dfrac{n+2}{2}.$$
\\[8pt]
\noindent{\bf Lemma 2.4}\cite{5}
Let $f$ be of the form
$$f(z)=F_0(z)+F_1(z)e^{\omega_1 z^q}+\cdots+F_n(z)e^{\omega_n z^q}.$$
where $\omega_j$ are pairwise distinct non-zero constants, and $F_j(z)$ are exponential polynomials of order at most $q-p$, with integers $p,q$ satisfying $1\le p\le q$. Then
$$T(r,f)=\frac{C_0 r^q}{2\pi}+O\left(r^{q-p}+\log r\right).$$
If $F_0(z)\not\equiv 0$, then
$$m\left(r,\frac{1}{f}\right)=O\left(r^{q-p}+\log r\right).$$
If $F_0(z)\equiv 0$, then
$$N\left(r,\frac{1}{f}\right)=\frac{C r^q}{2\pi}+O\left(r^{q-p}+\log r\right).$$
where
$$W=\{\overline{\omega}_1,\dots,\overline{\omega}_n\},W_0=W\cup\{0\},C=C(co(W)),C_0=C(co(W_0)).$$
\\[8pt]
\noindent{\bf Remark 2.5}
The convex hull $co(W)$ denotes the intersection of all closed convex sets containing $W$. Since $W$ consists of finitely many points, $co(W)$ is either a line segment or a convex polygon. Moreover, $C=C(co(W))$ and $C_0=C(co(W_0))$ denote the circumferences of $co(W)$ and $co(W_0)$, respectively.\\[8pt]
\noindent{\bf Lemma 2.6}\cite{22}
Let $f(z)$ be an entire function satisfying either $\rho(f)=\rho\ (1<\rho<\infty)$ or $\rho(f)=\infty$, and let $E\subset[1,\infty)$ be a set of finite logarithmic measure. Then there exists a sequence of points $\{z_k=r_ke^{i\theta_k}\}$ such that $|f(z_k)|=M(r_k,f)$, $\theta_k\in[0,2\pi)$, $\lim_{k\to\infty}\theta_k=\theta_0\in[0,2\pi)$, $r_k\notin E$, $r_k\to\infty$, and the following conclusions hold:
\begin{enumerate}
    \item[(i)] if $\rho(f)=\rho\ (1<\rho<\infty)$, then for any $\varepsilon_1\ (0<\varepsilon_1<\rho-1)$,
    $$r_k^{\rho-\varepsilon_1}<v(r_k)<r_k^{\rho+\varepsilon_1};$$
    \item[(ii)] if $\rho(f)=\infty$, then for any arbitrarily large $M>0$ and all sufficiently large $r_k$,
    $$r_k^{M}<v(r_k),$$
\end{enumerate}
where $v(r)$ denotes the central index of $f$ and $M(r,f)=\max_{|z|=r}|f(z)|$.

\baselineskip 15pt
\section{3. Proof of Theorem 1.7}

 Let $f$ be an entire solution of \eqref{1.1}. Then $f$ is transcendental. Indeed, if $f$ were a polynomial (in particular a constant), the left-hand side of \eqref{1.1} would be a polynomial, whereas the right-hand side is not: if $p_1e^{\lambda z}+p_2e^{-\lambda z}=P(z)$ for some polynomial $P$, then differentiating twice gives $\lambda^2P=P''$, and a comparison of degrees (for $\deg P\ge2$ the degrees $n$ and $n-2$ disagree; for $\deg P\le1$ one has $P''\equiv0$) forces $P\equiv0$; but that would mean $p_1e^{\lambda z}+p_2e^{-\lambda z}\equiv0$, that is, $p_1e^{2\lambda z}\equiv-p_2$, which is impossible because $p_1\neq0$ and $e^{2\lambda z}$ is non-constant for $\lambda\neq0$. For convenience we restate \eqref{1.1} as
\begin{equation}\label{3.1}
\begin{aligned}
f^4 + a f^2 (f')^2 + (f')^4 = p_1 e^{\lambda z} + p_2 e^{-\lambda z}.
\end{aligned}
\end{equation}
Differentiating gives
\begin{equation}\label{3.2}
\begin{aligned}
4f^3 f' + 2a f (f')^3 + 2a f^2 f' f'' + 4(f')^3 f'' = \lambda p_1 e^{\lambda z} - \lambda p_2 e^{-\lambda z}.
\end{aligned}
\end{equation}
Combining \eqref{3.1} and \eqref{3.2} yields
\begin{equation}\label{3.3}
\begin{aligned}
\lambda f^4 + a\lambda f^2 (f')^2 + \lambda (f')^4 + 4f^3 f' + 2a f (f')^3
&+ 2a f^2 f' f'' + 4(f')^3 f'' = 2\lambda p_1 e^{\lambda z}.
\end{aligned}
\end{equation}
Differentiating \eqref{3.3} gives
\begin{equation}\label{3.4}
\begin{aligned}
&4\lambda f^3 f' + a\lambda\big[2f(f')^3 + 2f^2 f' f''\big] + 4\lambda (f')^3 f'' + 4\big[3f^2(f')^2 + f^3 f''\big] \\
&+ 2a\big[(f')^4 + 3f(f')^2 f''\big] + 2a\big[2f(f')^2 f'' + f^2(f'')^2 + f^2 f' f'''\big] \\
&+ 4\big[3(f')^2(f'')^2 + (f')^3 f'''\big] = 2\lambda^2 p_1 e^{\lambda z}.
\end{aligned}
\end{equation}
Combining \eqref{3.3} and \eqref{3.4} gives
\begin{equation}\label{3.5}
\begin{aligned}
&10a f (f')^2 f'' + 2a f^2 f' f''' + 2a f^2 (f'')^2 + (12 - a\lambda^2)f^2(f')^2 + 4f^3 f'' - \lambda^2 f^4 \\
&+ 12(f')^2(f'')^2 + 4(f')^3 f''' + (2a - \lambda^2)(f')^4 = 0.
\end{aligned}
\end{equation}
Differentiating \eqref{3.5} gives
\begin{equation}\label{3.6}
\begin{aligned}
f'\big[&24a f (f'')^2 + 2a f^2 f^{(4)} + 2(12 - a\lambda^2)f(f')^2 + (36 - 2a\lambda^2)f^2 f'' \\
&- 4\lambda^2 f^3 + 24(f'')^3 + 4(f')^2 f^{(4)} + (18a - 4\lambda^2)(f')^2 f''\big] \\
&+ f'''\big[14a f (f')^2 + 6a f^2 f'' + 4f^3 + 36(f')^2 f''\big] = 0.
\end{aligned}
\end{equation}

We now prove that $f'''(z)/f'(z)$ is an entire function. Since $f'$ is entire, it suffices to show that
\[
\operatorname{ord}_{z_0}(f''')\ge\operatorname{ord}_{z_0}(f')\qquad\text{for every zero } z_0 \text{ of } f',
\]
where $\operatorname{ord}_{z_0}(h)$ denotes the order of the zero of $h$ at $z_0$.

Let $z_0$ be a zero of $f'$ of multiplicity $l\ge1$ and put $t=\operatorname{ord}_{z_0}(f''')$. We rewrite \eqref{3.6} in the form $f'(z)A(z)+f'''(z)B(z)=0$, where
\[
\begin{aligned}
A={}&24af(f'')^2+2af^2f^{(4)}+2(12-a\lambda^2)f(f')^2+(36-2a\lambda^2)f^2f''\\
&-4\lambda^2f^3+24(f'')^3+4(f')^2f^{(4)}+(18a-4\lambda^2)(f')^2f'',
\end{aligned}
\]
\[
B=14af(f')^2+6af^2f''+4f^3+36(f')^2f''
\]
are entire functions. Suppose that $t<l$. If $B(z_0)\neq0$, then $\operatorname{ord}_{z_0}(f'''B)=t<l\le\operatorname{ord}_{z_0}(f'A)$, so the two terms of $f'A+f'''B$ cannot cancel; hence
\[
B(z_0)=2f(z_0)^2\big(3af''(z_0)+2f(z_0)\big)=0 .
\]
We first show that $f(z_0)\neq0$. If $f(z_0)=f'(z_0)=0$, then $z_0$ is a zero of $f$ of multiplicity $m\ge2$, so the three terms on the left-hand side of \eqref{3.1} vanish at $z_0$ to the orders $4m$, $4m-2$ and $4m-4$ respectively; that is, the left-hand side vanishes at $z_0$ to order at least $4$, whereas the right-hand side $p_1e^{\lambda z}+p_2e^{-\lambda z}$ has only simple zeros (its zeros are the points where $e^{2\lambda z}=-p_2/p_1$, and at such a point its derivative equals $2\lambda p_1e^{\lambda z}\neq0$). This is a contradiction, so $f(z_0)\neq0$.

Since $f(z_0)\neq0$, the relation $B(z_0)=0$ gives $3af''(z_0)+2f(z_0)=0$. On the other hand, putting $f'(z_0)=0$ in \eqref{3.5} and dividing by $f(z_0)^2$, we obtain
\[
2a\big(f''(z_0)\big)^2+4f(z_0)f''(z_0)-\lambda^2f(z_0)^2=0 .
\]
Substituting $f''(z_0)=-(2/(3a))f(z_0)$ into this relation yields
\[
f(z_0)^2\left(\frac{8}{9a}-\frac{8}{3a}-\lambda^2\right)=-f(z_0)^2\left(\lambda^2+\frac{16}{9a}\right)=0,
\]
which contradicts $9a\lambda^2+16\neq0$. Consequently $t\ge l$ for every zero $z_0$ of $f'$, and $f'''(z)/f'(z)$ is entire.

Taking the Nevanlinna characteristic function on both sides of \eqref{3.1}, and applying the logarithmic derivative lemma together with Lemma 2.4, we obtain
\[
\begin{aligned}
\frac{C_0}{2\pi}r+o(r) &= T\left(r,p_1 e^{\lambda z}+p_2 e^{-\lambda z}\right) = T\left(r,f^4 + a f^2(f')^2 + (f')^4\right) \\
&= m\left(r,f^4 + a f^2(f')^2 + (f')^4\right) \\
&\le m\left(r,\frac{f^4 + a f^2(f')^2 + (f')^4}{f^4}\right)+m(r,f^4) \\
&\le 4T(r,f)+S(r,f),
\end{aligned}
\]
where $C_0=C(\mathrm{co}(W_0)),\ W_0=\{0,\lambda,-\lambda\}$. \\
Comparing the orders of growth on both sides, we obtain $\rho(f)\ge 1$ (equivalently: the left-hand side of \eqref{3.1}, being a polynomial in $f$ and $f'$, has order $\rho(f)$, whereas the right-hand side has order exactly $1$). Next, we shall prove that $\rho(f)=1$.
If $\rho(f)>1$, then \eqref{3.5} can be rewritten as
\begin{equation}\label{3.7}
\begin{aligned}
12(f')^2&(f'')^2 + 4(f')^3 f''' = -10af(f')^2 f'' - 2af^2 f' f''' - 2af^2(f'')^2 \\
&- (12-a\lambda^2)f^2(f')^2 - 4f^3 f'' + \lambda^2 f^4 - (2a-\lambda^2)(f')^4.
\end{aligned}
\end{equation}
By the Wiman-Valiron theory, there exists a set $E_1\subset(1,\infty)$ of finite logarithmic measure such that, for $|z|=r\notin[0,1]\cup E_1$ with $|f(z)|=M(r,f)$, we have
\begin{equation}\label{3.8}
\begin{aligned}
\frac{f^{(j)}(z)}{f(z)}=\left(\frac{v(r)}{z}\right)^j\big(1+o(1)\big),\ j=1,\dots,4.
\end{aligned}
\end{equation}
where $v(r)$ denotes the central index of $f$.

Combining this with Lemma 2.6 (applied with $E=E_2$), we obtain a sequence of points $\{z_n=r_ne^{i\theta_n}\}$ such that $|f(z_n)|=M(r_n,f)$, $\theta_n\in[0,2\pi)$, $r_n\notin E_1\cup E_2$, $r_n\to\infty$, and each $z_n$ satisfies \eqref{3.8}. Taking $\varepsilon_1=(\rho-1)/2>0$ yields

\begin{equation}\label{3.9}
\begin{aligned}
v(r_n)>r_n^{\rho-\varepsilon_1}=r_n^{\frac{\rho+1}{2}}>r_n.
\end{aligned}
\end{equation}
Substituting \eqref{3.8} into \eqref{3.7} yields
\begin{equation}\label{3.10}
\begin{aligned}
16\left(\frac{v(r_n)}{z_n}\right)^6\big(1+o(1)\big) &= \lambda^2 + (\lambda^2-16a)\left(\frac{v(r_n)}{z_n}\right)^4\big(1+o(1)\big) \\
&+ (a\lambda^2-16)\left(\frac{v(r_n)}{z_n}\right)^2\big(1+o(1)\big).
\end{aligned}
\end{equation}\\

From \eqref{3.9} and \eqref{3.10}, we have, since $|v(r_n)/z_n|\to\infty$ and the right-hand side of \eqref{3.10} is therefore $O\big(|v(r_n)/z_n|^4\big)$,
$$16\left(\frac{v(r_n)}{r_n}\right)^6\big(1+o(1)\big) \le M\left(\frac{v(r_n)}{r_n}\right)^4\big(1+o(1)\big),$$
where $M>0$ is a constant.

A further estimate gives
$$16r_n^{\rho+1}\big(1+o(1)\big) < 16\big(v(r_n)\big)^2\big(1+o(1)\big) \le M r_n^2\big(1+o(1)\big).$$
As $r_n\to\infty$, we have $\rho>1,$ $\rho+1>2$; the left-hand side grows faster than the right-hand side, which yields a contradiction. Hence $\rho(f)=1.$ Combining this with Lemma 2.2 on the order of derivatives of entire functions, we obtain $\rho(f')=\rho(f)=1.$\\

Set $\kappa=f'''/f'$. Since $\kappa$ is entire and $f$ has finite order, the logarithmic derivative estimate for entire functions of finite order gives
\[
T(r,\kappa)=m(r,\kappa)=O(\log r)
\]
outside a set of finite linear measure. Given $r$, choose $r'\in[r,2r]$ outside this exceptional set; by monotonicity of $T(r,\kappa)$,
\[
T(r,\kappa)\le T(r',\kappa)=O(\log r')=O(\log r),
\]
so the bound holds for all sufficiently large $r$, and $\kappa$ is a polynomial. If $\kappa\equiv0$, then $f'''\equiv0$ and $f$ is a polynomial, contrary to $f$ being transcendental; hence $\kappa$ is a non-zero polynomial of degree $n\ge0$. From $\kappa=f'''/f'$ we have
\begin{equation}\label{3.11}
\begin{aligned}
f''' - \kappa f' = 0.
\end{aligned}
\end{equation}
Applying Lemma 2.3 to $g=f'$, which satisfies $g''-\kappa g=0$, we obtain $1=\rho(f')=(n+2)/2$; hence $n=0$, that is, $\kappa$ is a non-zero constant.\\

Differentiating \eqref{3.11} gives $$f^{(4)}=\kappa f''.$$
Substituting into \eqref{3.6} yields
\begin{equation}\label{3.12}
\begin{aligned}
&f'\big[4(\kappa-\lambda^2)f^3 + (24-2a\lambda^2+14a\kappa)f(f')^2 + (36-2a\lambda^2+8a\kappa)f^2 f'' \\
&+ (18a-4\lambda^2+40\kappa)(f')^2 f'' + 24af(f'')^2 + 24(f'')^3\big] = 0.
\end{aligned}
\end{equation}
We claim that $f'\not\equiv 0$. Otherwise, $f$ would be a constant, and substituting it into \eqref{3.1} would give $f^4=p_1 e^{\lambda z}+p_2 e^{-\lambda z}$, which yields a contradiction.
From \(f' \not\equiv 0\) and \eqref{3.12} we have
\begin{equation}\label{3.13}
\begin{aligned}
&4(\kappa-\lambda^2)f^3 + (24-2a\lambda^2+14a\kappa)f(f')^2 + (36-2a\lambda^2+8a\kappa)f^2 f'' \\
&+ (18a-4\lambda^2+40\kappa)(f')^2 f'' + 24af(f'')^2 + 24(f'')^3 = 0.
\end{aligned}
\end{equation}
Differentiating \eqref{3.13} (which holds identically, as $f'$ has isolated zeros) and using \eqref{3.11}, we obtain
\begin{equation}\label{3.14}
\begin{aligned}
f'\big[&(48\kappa-12\lambda^2-2a\lambda^2\kappa+8a\kappa^2)f^2 + (24-2a\lambda^2+32a\kappa-4\lambda^2\kappa+40\kappa^2)(f')^2 \\
&+ (120-8a\lambda^2+92a\kappa)ff'' + (60a-8\lambda^2+152\kappa)(f'')^2\big] = 0.
\end{aligned}
\end{equation}
From \(f' \not\equiv 0\) and \eqref{3.14} we have,
\begin{equation}\label{3.15}
\begin{aligned}
&(48\kappa-12\lambda^2-2a\lambda^2\kappa+8a\kappa^2)f^2 + (24-2a\lambda^2+32a\kappa-4\lambda^2\kappa+40\kappa^2)(f')^2 \\
&+ (120-8a\lambda^2+92a\kappa)ff'' + (60a-8\lambda^2+152\kappa)(f'')^2 = 0.
\end{aligned}
\end{equation}
Differentiating \eqref{3.15} and using \eqref{3.11}, we obtain
\begin{equation}\label{3.16}
\begin{aligned}
(9\kappa-\lambda^2)(a\kappa+2)f + (14-a\lambda^2+23a\kappa-2\lambda^2\kappa+32\kappa^2)f'' = 0.
\end{aligned}
\end{equation}
\textbf{Case 1} If $(9\kappa-\lambda^2)(a\kappa+2)=0.$\\
\medskip
\noindent
\textbf{Case 1.1} If $9\kappa-\lambda^2=0$, then $f'''-(\lambda^2/9)f'=0$, which has the general solution
\[
f(z)=c_1 e^{\lambda z/3}+c_2 e^{-\lambda z/3}+c_0,
\]
where $c_0,c_1,c_2$ are constants. Substituting this into \eqref{3.1} yields
\begin{equation}\label{3.17}
\begin{aligned}
&\left(c_1^4+\frac{a\lambda^2}{9}c_1^4+\frac{\lambda^4}{81}c_1^4\right)e^{\frac{4}{3}\lambda z} + \left(c_2^4+\frac{a\lambda^2}{9}c_2^4+\frac{\lambda^4}{81}c_2^4\right)e^{-\frac{4}{3}\lambda z} \\
&+\left[\left(6+\frac{a\lambda^2}{9}\right)c_0^2 c_1^2 + \left(4-\frac{4\lambda^4}{81}\right)c_1^3 c_2\right]e^{\frac{2}{3}\lambda z} \\
&+\left[\left(6+\frac{a\lambda^2}{9}\right)c_0^2 c_2^2 + \left(4-\frac{4\lambda^4}{81}\right)c_1 c_2^3\right]e^{-\frac{2}{3}\lambda z} \\
&+\left[\left(4+\frac{2a\lambda^2}{9}\right)c_0 c_1^3 - p_1\right]e^{\lambda z} + \left[\left(4+\frac{2a\lambda^2}{9}\right)c_0 c_2^3 - p_2\right]e^{-\lambda z} \\
&+\left[4c_0^3 c_1 + \left(12-\frac{2a\lambda^2}{9}\right)c_0 c_1^2 c_2\right]e^{\lambda z/3} + \left[4c_0^3 c_2 + \left(12-\frac{2a\lambda^2}{9}\right)c_0 c_1 c_2^2\right]e^{-\lambda z/3} \\
&+c_0^4 + \left(12-\frac{2a\lambda^2}{9}\right)c_0^2 c_1 c_2 + \left(6-\frac{2a\lambda^2}{9}+\frac{2\lambda^4}{27}\right)c_1^2 c_2^2 = 0.
\end{aligned}
\end{equation}
By Lemma 2.1 and equation \eqref{3.17}, we obtain
\begin{equation}\label{3.18}
\begin{cases}
\left(1+\dfrac{a\lambda^2}{9}+\dfrac{\lambda^4}{81}\right)c_1^4 = 0 & (1') \\[4pt]
\left(1+\dfrac{a\lambda^2}{9}+\dfrac{\lambda^4}{81}\right)c_2^4 = 0 & (2') \\[4pt]
\left(6+\dfrac{a\lambda^2}{9}\right)c_0^2 c_1^2 + \left(4-\dfrac{4\lambda^4}{81}\right)c_1^3 c_2 = 0 & (3') \\[4pt]
\left(6+\dfrac{a\lambda^2}{9}\right)c_0^2 c_2^2 + \left(4-\dfrac{4\lambda^4}{81}\right)c_1 c_2^3 = 0 & (4') \\[4pt]
\left(4+\dfrac{2a\lambda^2}{9}\right)c_0 c_1^3 - p_1 = 0 & (5') \\[4pt]
\left(4+\dfrac{2a\lambda^2}{9}\right)c_0 c_2^3 - p_2 = 0 & (6') \\[4pt]
4c_0^3 c_1 + \left(12-\dfrac{2a\lambda^2}{9}\right)c_0 c_1^2 c_2 = 0 & (7') \\[4pt]
4c_0^3 c_2 + \left(12-\dfrac{2a\lambda^2}{9}\right)c_0 c_1 c_2^2 = 0 & (8') \\[4pt]
c_0^4 + \left(12-\dfrac{2a\lambda^2}{9}\right)c_0^2 c_1 c_2 + \left(6-\dfrac{2a\lambda^2}{9}+\dfrac{6\lambda^4}{81}\right)c_1^2 c_2^2 = 0 & (9')
\end{cases}
\end{equation}
By $(5')$ and $(6')$ of \eqref{3.18}, $\left(4+\dfrac{2a\lambda^2}{9}\right)c_0c_1^3=p_1\neq0$ and $\left(4+\dfrac{2a\lambda^2}{9}\right)c_0c_2^3=p_2\neq0$; in particular $a\lambda^2\neq-18$ and $c_0,c_1,c_2\neq0$.
Then, from $(1')$ in \eqref{3.18}, we get
\begin{equation}\label{3.19}
\begin{aligned}
1+\frac{a\lambda^2}{9}+\frac{\lambda^4}{81}=0.
\end{aligned}
\end{equation}
From $(7')$ of \eqref{3.18} and $c_0c_1\neq0$ we obtain
\begin{equation}\label{3.20}
\begin{aligned}
4c_0^2 + \left(12-\frac{2a\lambda^2}{9}\right)c_1 c_2 = 0.
\end{aligned}
\end{equation}
Thus $c_0^2=\left(\dfrac{a\lambda^2}{18}-3\right)c_1c_2.$  Substituting this into $(9')$ of \eqref{3.18} yields
\begin{equation}\label{3.21}
\begin{aligned}
16\left(6-\frac{2a\lambda^2}{9}+\frac{6\lambda^4}{81}\right)=3\left(12-\frac{2a\lambda^2}{9}\right)^2.
\end{aligned}
\end{equation}

Put $b=a\lambda^2/9$, $s=\lambda^4/81$ and $r=c_0^2/(c_1c_2)$. Equations \eqref{3.19} and \eqref{3.20} give $b=-1-s$ and $r=-(6-b)/2=-(7+s)/2$. Since $c_1^3c_2\neq0$, equation $(3')$ of \eqref{3.18} gives $(6+b)r+4(1-s)=0$, that is,
\[
-\frac{(5-s)(7+s)}{2}+4(1-s)=0,
\]
which reduces to $(s-9)(s+3)=0$.  On the other hand, substituting $b=-1-s$ and $r=-(7+s)/2$ into $(9')$ --- which is exactly \eqref{3.21} --- gives $3s^2+10s+115=0$. Neither $s=9$ nor $s=-3$ satisfies the latter equation, since $3\cdot81+90+115=448$ and $3\cdot9-30+115=112$. Thus Case 1.1 is impossible, and no transcendental entire solutions arise from it.

\medskip
\noindent
\textbf{Case 1.2}  $a\kappa+2=0$.
Choose $t\in\C\setminus\{0\}$ with $t^2=\kappa=-2/a$. The general solution of \eqref{3.11} is
\[
f=c_1e^{tz}+c_2e^{-tz}+c_0,
\]
where $c_1c_2\ne0$. This expression applies to complex $a$ without a sign restriction. Put $s=t^4$ and $d=c_1c_2$. From $at^2=-2$, substitution into the left-hand side of \eqref{3.1} gives
\[
\begin{aligned}
Q={}&(s-1)(c_1^4e^{4tz}+c_2^4e^{-4tz})\\
&+4[c_0^2+(1-s)d](c_1^2e^{2tz}+c_2^2e^{-2tz})\\
&+4c_0(c_0^2+4d)(c_1e^{tz}+c_2e^{-tz})\\
&+c_0^4+16c_0^2d+(10+6s)d^2.
\end{aligned}
\]
If $s\ne1$, the nonzero terms with exponents $\pm4t$ force $\lambda=\pm4t$. The coefficients of $e^{\pm2tz}$ and $e^{\pm tz}$ must vanish. They give
\[
c_0^2+(1-s)d=0,\qquad c_0(c_0^2+4d)=0.
\]
The first equation rules out $c_0=0$, so $c_0^2=-4d$ and $s=-3$. The constant term is then $-56d^2\ne0$, a contradiction.

If $s=1$ and $c_0=0$, then $Q=16d^2$ is constant, which is impossible. If $s=1$ and $c_0\ne0$, the terms with exponents $\pm2t$ force $\lambda=\pm2t$. The coefficients of $e^{\pm tz}$ give $c_0^2=-4d$, but the constant term is then $-32d^2\ne0$, again a contradiction. Hence Case 1.2 is also impossible.\\
\medskip
\textbf{Case 2 } $(9\kappa-\lambda^2)(a\kappa+2)\neq 0$. From \eqref{3.16}, we obtain
$$14-a\lambda^2+23a\kappa-2\lambda^2\kappa+32\kappa^2\neq 0.$$
From \eqref{3.11}, we have $f''=\kappa f+d$, where $d$ is a constant. Substituting this into \eqref{3.16} gives
\[
\begin{aligned}
&\left[(9\kappa-\lambda^2)(a\kappa+2)+\left(14-a\lambda^2+23a\kappa-2\lambda^2\kappa+32\kappa^2\right)\kappa\right]f \\
&+d\left(14-a\lambda^2+23a\kappa-2\lambda^2\kappa+32\kappa^2\right)=0.
\end{aligned}
\]
We claim that $d=0$. Otherwise, if $d\neq 0$, then
$$d\left(14-a\lambda^2+23a\kappa-2\lambda^2\kappa+32\kappa^2\right)\neq 0.$$
Since $f\not\equiv 0$, it follows that
$$(9\kappa-\lambda^2)(a\kappa+2)+\left(14-a\lambda^2+23a\kappa-2\lambda^2\kappa+32\kappa^2\right)\kappa\neq 0,$$
Thus we deduce that $f$ is a constant, which contradicts the fact that $f$ is transcendental. Hence $f''=\kappa f$.
Substituting $f''-\kappa f=0$ and $f'''-\kappa f'=0$  into \eqref{3.5}, we obtain
\begin{equation}\label{3.22}
\begin{aligned}
&(12a\kappa+12-a\lambda^2+12\kappa^2)f^2(f')^2 + (2a\kappa^2+4\kappa-\lambda^2)f^4 \\
&+(4\kappa+2a-\lambda^2)(f')^4 = 0.
\end{aligned}
\end{equation}
Differentiating \eqref{3.22} gives
\begin{equation}\label{3.23}
\begin{aligned}
&(12\kappa^3 + 16a\kappa^2 - a\lambda^2\kappa + 20\kappa - 2\lambda^2)f^2 \\
&+ (20\kappa^2 + 16a\kappa - a\lambda^2 - 2\kappa\lambda^2 + 12)(f')^2 = 0.
\end{aligned}
\end{equation}
We must have
\begin{equation}\label{3.24}
\begin{cases}
12\kappa^3 + 16a\kappa^2 - a\lambda^2\kappa + 20\kappa - 2\lambda^2 = 0 \\
20\kappa^2 + 16a\kappa - a\lambda^2 - 2\kappa\lambda^2 + 12 = 0
\end{cases}
\end{equation}

Otherwise the two coefficients in \eqref{3.23} are not both zero, and $\dfrac{f'}{f}=b$ for some non-zero constant $b$; then $f(z)=e^{bz+c}$, $c\in\mathbb{C}$, and substituting this into \eqref{3.1} yields
$$(1+ab^2+b^4)e^{4bz+4c}=p_1 e^{\lambda z}+p_2 e^{-\lambda z}.$$
If $4b\notin\{\lambda,-\lambda\}$, the four exponentials involved are linearly independent, so $p_1=p_2=0$, a contradiction; if $4b=\lambda$ (respectively $4b=-\lambda$), the terms containing $e^{\lambda z}$ (respectively $e^{-\lambda z}$) combine and we get $p_2=0$ (respectively $p_1=0$), again a contradiction. Hence \eqref{3.24} must hold.

Solving \eqref{3.24}: if $16\kappa=\lambda^2$, then the second equation of \eqref{3.24} reduces to $12(1-\kappa^2)=0$, so $\kappa^2=1$ and we are in Case 2.1 below; otherwise, eliminating $a$ from \eqref{3.24} gives
$$(\kappa^2-1)(\lambda^2-4\kappa)=0.$$

\textbf{Case 2.1} $\kappa^2=1$.\\
\medskip
\noindent
\textbf{Case 2.1.1} $\kappa=1$.
Since $f''=f$, we have $f=c_1e^z+c_2e^{-z}$, where $c_1c_2\ne0$. Substituting into \eqref{3.1} gives
\begin{equation}\label{3.25}
\begin{aligned}
&(2+a)c_1^4e^{4z}+(2+a)c_2^4e^{-4z}
 +(12-2a)c_1^2c_2^2\\
&\qquad=p_1e^{\lambda z}+p_2e^{-\lambda z}.
\end{aligned}
\end{equation}
The constant term must vanish, so $a=6$. The remaining terms imply $\lambda=\pm4$. If $\lambda=4$, then $p_1=8c_1^4$ and $p_2=8c_2^4$; if $\lambda=-4$, then $p_1=8c_2^4$ and $p_2=8c_1^4$.

\medskip

\noindent\textbf{Case 2.1.2.} $\kappa=-1$.
Since $f''=-f$, we have $f=c_1e^{iz}+c_2e^{-iz}$, with $c_1c_2\ne0$. Equation \eqref{3.1} becomes
\begin{equation}\label{3.26}
\begin{aligned}
&(2-a)c_1^4e^{4iz}+(2-a)c_2^4e^{-4iz}
 +(12+2a)c_1^2c_2^2\\
&\qquad=p_1e^{\lambda z}+p_2e^{-\lambda z}.
\end{aligned}
\end{equation}
The constant term gives $a=-6$, and the remaining terms give $\lambda=\pm4i$. If $\lambda=4i$, then $p_1=8c_1^4$ and $p_2=8c_2^4$; if $\lambda=-4i$, these two relations are interchanged.

\medskip
\noindent\textbf{Case 2.2.} $\kappa=\lambda^2/4$ .\\
The equation $f''=\kappa f$ gives $f=c_1e^{\lambda z/2}+c_2e^{-\lambda z/2}$, where $c_1c_2\ne0$. Substitution into \eqref{3.1} yields
\begin{equation}\label{3.27}
\begin{aligned}
&\left(1+\frac{a\lambda^2}{4}+\frac{\lambda^4}{16}\right)
 (c_1^4e^{2\lambda z}+c_2^4e^{-2\lambda z})\\
&\quad+4\left(1-\frac{\lambda^4}{16}\right)
 (c_1^3c_2e^{\lambda z}+c_1c_2^3e^{-\lambda z})\\
&\quad+\left(6-\frac{a\lambda^2}{2}+\frac{3\lambda^4}{8}\right)c_1^2c_2^2
 =p_1e^{\lambda z}+p_2e^{-\lambda z}.
\end{aligned}
\end{equation}
By Lemma 2.1 and \eqref{3.27}, we have
\[
1+\frac{a\lambda^2}{4}+\frac{\lambda^4}{16}=0,\qquad 6-\frac{a\lambda^2}{2}+\frac{3\lambda^4}{8}=0.
\]
Substituting $a\lambda^2=-4-\frac{\lambda^4}{4}$ into the second equation yields $8+\frac{\lambda^4}{2}=0$, so that $\lambda^4=-16$.
Substituting $\lambda^4=-16$ into $1+\frac{a\lambda^2}{4}+\frac{\lambda^4}{16}=0$, we get $a\lambda^2=0$, which contradicts the assumption $a\lambda^2\neq0$.
Thus, Case 2.2 is impossible.

\medskip
\noindent\textbf{Sufficiency.}\ \ Conversely, suppose that $(a,\lambda^2)=(6,16)$ or $(a,\lambda^2)=(-6,-16)$, and put $t=\lambda/4$, $f(z)=c_1e^{tz}+c_2e^{-tz}$ with $8c_1^4=p_1$ and $8c_2^4=p_2$. In both cases
\[
t^4=\frac{\lambda^4}{256}=1,\qquad at^2=\frac{a\lambda^2}{16}=6 .
\]
Set $X=c_1e^{tz}$, $Y=c_2e^{-tz}$, $u=X^2+Y^2$ and $v=2XY$; then $f^2=u+v$ and $(f')^2=t^2(u-v)$, so that
\[
\begin{aligned}
f^4+af^2(f')^2+(f')^4
&=(u+v)^2+at^2(u^2-v^2)+t^4(u-v)^2\\
&=u^2(1+at^2+t^4)+v^2(1-at^2+t^4)+2uv(1-t^4).
\end{aligned}
\]
Since $at^2=6$ and $t^4=1$, this reduces to
\[
8u^2-4v^2=8(X^2+Y^2)^2-16X^2Y^2=8X^4+8Y^4=8c_1^4e^{\lambda z}+8c_2^4e^{-\lambda z}=p_1e^{\lambda z}+p_2e^{-\lambda z},
\]
that is, $f$ solves \eqref{1.1}. Together with the necessity established above, this completes the proof.

\mbox{}
\\[8pt]
{\bf Acknowledgements}\ \ We thank the referees for their time and comments.
\\[8pt]
{\bf Conflict of Interest}\ \ The authors declare no conflict of interest.
\\[8pt]
{\bf Availability of Data and Material}\ \ Not applicable.

\end{document}